\documentclass[11pt]{article}
\usepackage[T1]{fontenc}
\usepackage{lmodern}
\usepackage{amsmath,amssymb,amsthm,mathtools}
\usepackage[a4paper,left=28mm,right=28mm,top=25mm,bottom=25mm]{geometry}
\usepackage{microtype}
\usepackage{enumitem}
\usepackage{xcolor}
\usepackage[hidelinks]{hyperref}
\hypersetup{
 pdftitle={(k,r)-linked graphs and nonseparating trees},
 pdfauthor={Qinfei Tang, Qinghai Liu, Yanmei Hong},
 pdfsubject={Disjoint rooted connected subgraphs and nonseparating trees},
 pdfkeywords={rooted graph, linkage, edge bound, nonseparating tree}
}
\usepackage[nameinlink,noabbrev]{cleveref}
\setlist[enumerate]{label=\textup{(\roman*)},leftmargin=2.2em}
\numberwithin{equation}{section}
\newtheorem{theorem}{Theorem}[section]
\newtheorem{lemma}[theorem]{Lemma}
\newtheorem{claim}[theorem]{Claim}
\newtheorem{observation}[theorem]{Observation}

\newtheorem{corollary}[theorem]{Corollary}
\theoremstyle{remark}

\makeatletter
\renewcommand{\@maketitle}{%
 \begin{center}
  {\LARGE \@title\par}
  \ifx\@author\@empty\else
   \vskip 1.2em
   {\large\begin{tabular}[t]{c}\@author\end{tabular}\par}
  \fi
  \ifx\@date\@empty\else\vskip 1em{\@date\par}\fi
 \end{center}
 \vskip .7em
}
\makeatother
\title{$(k,r)$-linked graphs and nonseparating trees%
  \thanks{This work was partially supported by NSFC under grant 12671401,
  FJSTILOIC and FJNSF under grant 2021ZR142, 2021J01624.}}
\author{%
  Qinfei Tang\(^{a}\), Qinghai Liu\(^{b,c,d}\), Yanmei Hong\(^{d,e}\)%
  \thanks{Corresponding author.\newline
  \href{mailto:tqf9500@126.com}{tqf9500@126.com} (Q.~Tang),
  \href{mailto:qliu@fzu.edu.cn}{qliu@fzu.edu.cn} (Q.~Liu),
  \href{mailto:yhong@fzu.edu.cn}{yhong@fzu.edu.cn} (Y.~Hong).}\\[.3em]
  \small\itshape \(^{a}\)Department of Mathematics Research, Fujian Institute of Education\\
  \small\itshape \(^{b}\)Center for Discrete Mathematics, Fuzhou University\\
  \small\itshape \(^{c}\)Fujian Science \& Technology Innovation Laboratory for Optoelectronic Information of China,\\
  \small\itshape \(^{d}\)Center for Applied Mathematics of Fujian Province\\
  \small\itshape \(^{e}\)School of Mathematics and Statistics, Fuzhou University\\
  \small\itshape Fuzhou, Fujian, 350108, China%
}
\date{}

\newcommand{\revadd}[1]{{#1}}
\newcommand{\revblue}[1]{{#1}}

\begin{document}
\maketitle
\begin{abstract}
Let \(k\) and \(r\) be positive integers. A graph \(G\) of order at least \(k+r\) is \((k,r)\)-linked if, for any two disjoint vertex sets \(A,B\subseteq V(G)\) with \(|A|=k\) and \(|B|=r\), there exist two vertex-disjoint connected subgraphs of \(G\) containing \(A\) and \(B\), respectively. Du, Li, Xie and Yu obtained a partial characterization of \((2,r)\)-linked graphs. In this paper, we extend their result to \((k,r)\)-linked graphs for arbitrary positive integers \(k\) and \(r\). The underlying edge bound is sharp for all \(k,r\ge 2\). As a consequence, every \(2(k+r-1)\)-connected graph is \((k,r)\)-linked. Moreover, for any such graph \(G\) and any two disjoint vertex sets \(A,B\subseteq V(G)\) with \(|A|=k\) and \(|B|=r\), there exists a tree \(T\) in \(G\) containing \(A\) and avoiding \(B\) such that all leaves of \(T\) belong to \(A\) and \(G-V(T)\) is connected.
\end{abstract}


\section{Introduction}\label{sec:introduction}

All graphs are finite and simple. For a graph \(G\), we write \(v(G)=|V(G)|\) and \(e(G)=|E(G)|\). We identify a connected subgraph with its vertex set when convenient. For any \(W\subseteq V(G)\), \(N_G(W)\) denotes the neighbourhood of \(W\) in \(G\), and \(N_G[W]=N_G(W)\cup W\) is its closed neighbourhood. We write \(G[W]\) for the subgraph of \(G\) induced by \(W\). For disjoint vertex sets \(W,Z\), let \(E_G(W,Z)\) be the set of edges with one end in each set. For \(v\in V(G)\) and \(Z\subseteq V(G)\), write \(d_G(v,Z)=|N_G(v)\cap Z|\). For \(W\subseteq V(G)\), let \(\rho_G(W)\) denote the number of edges of \(G\) with at least one endpoint in \(W\).

Let \(A\) and \(B\) be disjoint nonempty vertex sets of a graph \(G\). \revadd{We write \(\mathcal G=(G;A,B)\) for the rooted graph with root sets \(A\) and \(B\).} We call \revadd{\(\mathcal G\)} \emph{feasible} if \(G\) has vertex-disjoint connected subgraphs containing \(A\) and \(B\), respectively. When \(|A|=k\) and \(|B|=r\), we call this a \emph{\((k,r)\)-rooted graph}. A graph \revadd{\(G\)} of order at least \(k+r\) is \emph{\((k,r)\)-linked} if \revadd{\((G;A,B)\) is feasible for every choice of disjoint root sets \(A,B\) of sizes \(k,r\), respectively}. Chen, Gould and Yu~\cite{ChenGouldYu2003} used this notion in their study of nonseparating paths. The \((2,2)\) case is the problem of finding two disjoint paths with prescribed pairs of ends. The structure of graphs without such paths was described by Seymour~\cite{Seymour1980} and Thomassen~\cite{Thomassen1980}.

More generally, a graph is \(\ell\)-linked if it has at least \(2\ell\) vertices and any \(\ell\) disjoint pairs of vertices can be joined by disjoint paths. Bollob\'as and Thomason~\cite{BollobasThomason1996} proved that every \(22\ell\)-connected graph is \(\ell\)-linked. Thomas and Wollan~\cite{ThomasWollan2005} improved this bound to \(10\ell\), using an edge bound for rooted linkages.

The same question can be asked for more than two root sets. Knitted graphs require disjoint connected subgraphs for all parts of every partition of a prescribed root set; see Kawarabayashi and Yu~\cite{KawarabayashiYu2026}. Here we study partitions into two sets and seek a sharp edge bound when the required connected subgraphs do not exist.

Du, Li, Xie and Yu~\cite{DuLiXieYu2024} proved an edge bound for \((2,r)\)-rooted graphs that are not feasible. They used this bound to find nonseparating paths avoiding specified vertices. In this paper, we allow both root sets to have arbitrary positive size. The bound depends only on the total number of roots. It is sharp for each pair of sizes at least two.

We complete all roots to a clique when counting edges. This treats the two root sets in the same way and gives an additive term of one. When one root set has size two, the proof also gives the bound in \cite{DuLiXieYu2024} with their completion convention. In that convention, the pair of path ends is not completed.

We first define the reduction used in the statement.
Let \revadd{\(T=A\cup B\)}, an \emph{\revadd{\(T\)-collection}} is a family \(\mathcal X\) of nonempty, pairwise disjoint subsets of \revadd{\(V(G)\setminus T\)} such that no edge joins two distinct members. The empty collection is allowed. To form \(G/\mathcal X\), delete all members of \(\mathcal X\) and add all missing edges within each original neighbourhood \(N_G(X)\). Since no edge joins distinct members, all these neighbourhoods remain after the deletion. \revadd{For the rooted graph \(\mathcal G=(G;A,B)\), let \(\mathcal G/\mathcal X\) denote the graph obtained from \(G/\mathcal X\) by adding all missing edges within \(A\cup B\). In particular, \(\mathcal G/\varnothing\) is obtained from \(G\) by completing \(A\cup B\) to a clique.} We use this last operation only to count edges.

Our main result is the following.

\begin{theorem}\label{thm:main}
Let \(k,r\) be positive integers, and let \revadd{\(\mathcal G=(G;A,B)\)} be a
\((k,r)\)-rooted graph that is not feasible.
There is an \((A\cup B)\)-collection \(\mathcal X\) such that
\begin{enumerate}[ref=\roman*,topsep=3pt,itemsep=2pt,parsep=0pt]
\item\label{item:main-boundary}
\(|N_G(X)|\le k+r-1\) for every \(X\in\mathcal X\);
\item\label{item:main-edge}
\(\revadd{e(\mathcal G/\mathcal X)}
 \le (k+r-1)v(G/\mathcal X)-\binom{k+r}{2}+1\).
\end{enumerate}
\end{theorem}

\revadd{The edge bound in Theorem~\ref{thm:main} is sharp for every \(k,r\ge2\). Take disjoint independent sets \(A=\{a_1,\ldots,a_k\}\) and \(B=\{b_0,\ldots,b_{r-1}\}\), together with a clique on the nonroot vertex set \(\{u\}\cup Z\), where \(u\notin Z\) and \(|Z|\ge\max\{r,3\}\). Add all edges between \(A\) and \(B\). Join \(u\) to all of \(A\cup\{b_0\}\). Join each vertex of \(Z\) to all of \((A\setminus\{a_k\})\cup(B\setminus\{b_0\})\), and add no other edges. Let \(G\) be the resulting graph and put \(\mathcal G=(G;A,B)\). Clearly, \(\mathcal G\) is not feasible, and \(\{Z\}\) is an \((A\cup B)\)-collection with \(|N_G(Z)|=k+r-1\).
Moreover, \(\mathcal G/\{Z\}=K_{k+r+1}\), so
\[
 e(\mathcal G/\{Z\})
 =\binom{k+r+1}{2}
 =(k+r-1)(k+r+1)-\binom{k+r}{2}+1.
\]
Hence \(\{Z\}\) attains equality in \textup{(\ref{item:main-edge})}.}

The main step in the proof is to replace the use of path order by local connections for general root sets. In the \((2,r)\) case, one of the two connected subgraphs can be taken to be a path. The proof in~\cite{DuLiXieYu2024} uses the order of vertices on this path. \revadd{For larger root sets, we use two local connection lemmas to handle minimal connected subgraphs that need not be paths. These lemmas connect two prescribed groups of boundary vertices disjointly through a deleted set, also allowing one prescribed interior vertex as a root. The proof combines these local extensions after root deletion or edge contraction with Menger's theorem and edge counts.}

The edge bound gives a connectivity condition for
\((k,r)\)-linked graphs.

\begin{corollary}\label{cor:connectivity}
Let \(k,r\) be positive integers.
Every \(2(k+r-1)\)-connected graph is \((k,r)\)-linked.
\end{corollary}

\begin{proof}
Let \(G\) be \(2(k+r-1)\)-connected, and let \(A,B\) be
disjoint vertex sets with \(|A|=k\) and \(|B|=r\).
\revadd{Put \(\mathcal G=(G;A,B)\).}
If one root set is a singleton, deleting its vertex leaves
a connected graph.
This graph contains a connector for the other root set,
so \((G;A,B)\) is feasible.
Thus assume \(k,r\ge2\).
\revadd{If \(\mathcal G\) were not feasible, Theorem~\ref{thm:main}
would give an \((A\cup B)\)-collection \(\mathcal X\)
satisfying \textup{(\ref{item:main-boundary})} and
\textup{(\ref{item:main-edge})}.
If \(\mathcal X=\varnothing\), then
\[
 e(G)\le e(\mathcal G/\varnothing)
 \le (k+r-1)v(G)-\binom{k+r}{2}+1<(k+r-1)v(G),
\]
contrary to \(\delta(G)\ge2(k+r-1)\). If \(\mathcal X\ne\varnothing\), then \(|N_G(X)|\le k+r-1\), which contradicts \(\kappa(G)\ge2(k+r-1)\).}
\end{proof}

A tree \(T\) in \(G\) is \emph{nonseparating} if \(G-V(T)\)
is connected.
Nonseparating paths already arise in Tutte's work~\cite{Tutte1963}.
Hong and Lai~\cite{HongLai2013} proved that every \((k+1)\)-connected graph has a nonseparating tree through
any \(k\) specified vertices and avoiding one further vertex.
The tree can be chosen with all its leaves among the specified
\(k\) vertices.
We allow the tree to avoid any prescribed set of \(r\) vertices.
Corollary~\ref{cor:connectivity} gives the following tree
conclusion.

\begin{corollary}\label{cor:nonseparating}
Let \(k,r\) be positive integers, and let \(G\) be a
\(2(k+r-1)\)-connected graph.
If \(A,B\subseteq V(G)\) are disjoint, with
\(|A|=k\) and \(|B|=r\), then there is a tree \(T\) such that
\[
 A\subseteq V(T)\subseteq V(G)\setminus B,
 \qquad G-V(T)\text{ is connected},
\]
and every leaf of \(T\) belongs to \(A\).
\end{corollary}

When \(k=2\), the tree is a path, and this gives the
connectivity bound of Du, Li, Xie and Yu~\cite{DuLiXieYu2024}.
The uniform bound need not be sharp.
For \(r=1\), Hong and Lai's bound is \(k+1\).
Our proof also gives this bound.
Also, Xie's theorem that every \(6\)-connected graph is
\((2,3)\)-linked~\cite{Xie19}, together with
Lemma~\ref{lem:connected-complement}, gives a nonseparating
tree through any three specified vertices and avoiding any
two further specified vertices.

\revadd{We prove Theorem~\ref{thm:main} by induction on the number of
vertices, simultaneously for all root-set sizes.
Du, Li, Xie and Yu~\cite{DuLiXieYu2024} instead prove their edge bound
jointly with an auxiliary theorem on critically feasible rooted graphs.
Our local connection lemmas force each member of a collection arising
after contraction to meet a fixed neighbourhood in a minimal connector.
Disjointness and the connector's degree bound limit the number of members,
contradicting the edge count.}

Section~\ref{sec:preliminaries} gives the preliminary lemmas.
We prove \revadd{the existence assertion of} Theorem~\ref{thm:main} in
Section~\ref{sec:proof}.
We also recover the two-root bound there.
Section~\ref{sec:applications} proves
Corollary~\ref{cor:nonseparating}.

\section{Preliminaries}\label{sec:preliminaries}

A vertex set disjoint from the roots is \emph{root-free}.
\revadd{Let \(\mathcal G=(G;A,B)\) be a rooted graph, and put \(T=A\cup B\). For every \(T\)-collection \(\mathcal X\), we define the \emph{excess} of \(\mathcal G\) with respect to \(\mathcal X\) as}
\[
 \revadd{\xi(\mathcal G,\mathcal X)
 =e(\mathcal G/\mathcal X)-(|T|-1)v(G/\mathcal X)+\binom{|T|}{2}.}
\]

\revadd{Equivalently, if \(H=G/\mathcal X\) and \(F=V(H)\setminus T\), then}
\[
 \revadd{\xi(\mathcal G,\mathcal X)=\rho_H(F)-(|T|-1)|F|.}
\]
\revadd{We write \(\xi(\mathcal G)\) for \(\xi(\mathcal G,\varnothing)\).}

A \(T\)-collection \(\mathcal X\) is \emph{legal} in \revadd{\(G\)} if
\revadd{\(|N_G(X)|\le |T|-1\)} for every \(X\in\mathcal X\).
It is a \emph{certificate} if it is legal and
\revadd{\(\xi(\mathcal G,\mathcal X)\le1\)}.
\revadd{A certificate \(\mathcal X\) is \emph{minimum} if it minimizes
\(\bigl|\bigcup_{X\in\mathcal X}X\bigr|\) among all certificates.
By splitting members into their induced components, we may always
assume that every member is connected.}
For a single set \(X\), write \revadd{\(G/X=G/\{X\}\)}.

\begin{observation}\label{obs:excess-bookkeeping}
\revadd{Let \(\mathcal G=(G;A,B)\) and \(T=A\cup B\). Let \(\mathcal X,\mathcal X'\) be \(T\)-collections such that each member of \(\mathcal X'\) is contained in a member of \(\mathcal X\). Put \(I=V(G/\mathcal X')\setminus V(G/\mathcal X)\). Then}
\[
 \revadd{\xi(\mathcal G,\mathcal X')-\xi(\mathcal G,\mathcal X)
 \le \rho_{G/\mathcal X'}(I)-(|T|-1)|I|.}
\]
\end{observation}

An \emph{\(A\)-connector} is a connected subgraph containing \(A\).
An induced \(A\)-connector \(J\) is \emph{vertex-minimal} if
no proper induced subgraph of \(J\) is an \(A\)-connector.

\revadd{%
\begin{theorem}\label{thm:root-injection}
Let \(A\) be a nonempty vertex set of a graph \(P\) containing an \(A\)-connector. Let \(S\subseteq V(P)\) be contained in every \(A\)-connector in \(P\). If \(S\setminus\{u\}\) is contained in one component of \(P-u\) for every \(u\in S\setminus A\), then \(|S|\le |A|\).
\end{theorem}

\begin{proof}
Since \(A\ne\varnothing\), the inequality holds if \(|S|\le1\). Assume \(|S|\ge2\). Let \(L\) be the component of \(P\) containing \(A\). Then \(S\subseteq V(L)\). For each \(u\in S\setminus A\), let \(C_u\) be the component of \(L-u\) containing \(S\setminus\{u\}\). Some other component \(D_u\) of \(L-u\) contains a vertex \(a_u\in A\). Otherwise, \(C_u\) would be an \(A\)-connector avoiding \(u\). Since \(S\cap V(D_u)=\emptyset\), we have \(a_u\in A\setminus S\). Also, \(D_u\) has a neighbour at \(u\) because \(L\) is connected.

For distinct \(u,w\in S\setminus A\), we have \(w\notin V(D_u)\). Thus in \(L-w\), the vertex \(a_u\) is connected through \(D_u\) to \(u\in V(C_w)\), whereas \(a_w\in V(D_w)\). Hence \(a_u\ne a_w\) for all distinct \(u,w\in S\setminus A\). Thus \(|S\setminus A|\le |A\setminus S|\), and adding \(|S\cap A|\) to both sides gives \(|S|\le |A|\).
\end{proof}
}

\section{Proof of the main theorem}\label{sec:proof}

\subsection{Local connections}\label{sec:local}

\begin{lemma}\label{lem:composition}
\revblue{Let \(G\) have root sets \(A,B\), and put \(T=A\cup B\). For a legal \(T\)-collection \(\mathcal X\) in \(G\), let \(H=G/\mathcal X\).
If \(\mathcal Y\) is a legal \(T\)-collection in \(H\), then there is a legal \(T\)-collection \(\mathcal Z\) in \(G\) such that \(G/\mathcal Z=H/\mathcal Y\).
In particular, a certificate in \(H\) gives a certificate in \(G\).}
\end{lemma}

\revadd{%
\begin{proof}
For each \(X\in\mathcal X\), \revblue{\(N_G(X)\)} is a clique in \(H\),
so it intersects at most one member of \(\mathcal Y\).
Form \(\mathcal Z\) from \(\mathcal Y\) by adjoining to each \(Y\in\mathcal Y\)
all \(X\in\mathcal X\) with \revblue{\(N_G(X)\cap Y\ne\varnothing\)},
and retaining the other members of \(\mathcal X\).
Each enlarged \(Y\) has \revblue{\(G\)}-neighbourhood \(N_H(Y)\),
while the remaining members of \(\mathcal X\) retain their original neighbourhoods.
Hence \(\mathcal Z\) is legal and \revblue{\(G/\mathcal Z=H/\mathcal Y\)},
which also proves the certificate assertion.
\end{proof}
}

\begin{lemma}\label{lem:clique-absorption}
Suppose that \revblue{\((G;A,B)\)} is not feasible. \revadd{Let \(T=A\cup B\), and let \(S\) be a clique in \revblue{\(G\)} with \(|S|\ge |T|\).}
There is a nonempty connected set
\revblue{\(C\subseteq V(G)\setminus T\)}, meeting \(S\), such that
\[
 \revblue{|N_G(C)|<|T|}
 \quad\hbox{and}\quad
 \revblue{(G/C;A,B)}\text{ is not feasible}.
\]
\end{lemma}

\begin{proof}
\revadd{There cannot be \(|T|\) disjoint \(S\)--\(T\) paths. Otherwise, joining their \(S\)-ends within the clique \(S\) according as their \(T\)-ends lie in \(A\) or \(B\) would give disjoint connectors for \(A\) and \(B\). By Menger's theorem, the clique \(S\setminus Z \neq \emptyset\) for a minimum \(S\)--\(T\) separator \(Z\). Let \(C\) be the component of \revblue{\(G-Z\)} containing \(S\setminus Z\), then \(C\cap T=\varnothing\).}

\revadd{By Menger's theorem, there are \(|Z|\) disjoint \(S\)--\(T\) paths and each contains exactly one vertex of \(Z\). For \(z\in Z\), let \(P_z\) be the segment of its path from the \(S\)-end to \(z\). This segment starts in \(S\) and stays in \(C\) until it reaches \(z\). Thus \revblue{\(N_G(C)=Z\)} and \revblue{$|N_G(C)| <|T|$}.}

For disjoint subsets \(Z_A,Z_B\subseteq Z\), use the paths \(P_z\) for \(z\in Z_A\cup Z_B\), and join their \(S\)-ends separately for the two subsets inside the clique \(S\). If \revblue{\(G/C\)} had disjoint connectors \(K_A,K_B\), apply this construction to \(Z_A=Z\cap V(K_A)\) and \(Z_B=Z\cap V(K_B)\). Retain the original edges of each connector and replace its added boundary edges by the corresponding local connection. This would give a linkage in \revblue{\(G\)}. Hence \revblue{\((G/C;A,B)\)} is not feasible.
\end{proof}

\begin{lemma}\label{lem:no-safe}
\revblue{Let \(\mathcal G=(G;A,B)\) be a counterexample to Theorem~\ref{thm:main} of minimum order.}
For every nonempty root-free set \(X\subseteq V(G)\), the rooted graph \((G/X;A,B)\) is feasible.
\end{lemma}

\begin{proof}
\revadd{Suppose that \((G/X;A,B)\) is not feasible. If \(|N_G(X)|<|A\cup B|\), then \(\{X\}\) is legal. By the minimality of \(G\), \(G/X\) has a certificate, which Lemma~\ref{lem:composition} lifts to \(G\), a contradiction. Otherwise apply Lemma~\ref{lem:clique-absorption} to the clique \(S=N_G(X)\) in \(H=G/X\). It gives a root-free set \(C\) such that \(|N_H(C)|<|A\cup B|\) and \((H/C;A,B)\) is not feasible. Since \(C\) meets \(S\), \(N_G(X\cup C)=N_H(C)\). Again by minimality, \(H/C\) has a certificate. Applying Lemma~\ref{lem:composition} to \(\{X\cup C\}\) lifts it to \(G\), a contradiction.}
\end{proof}

\revblue{For a graph \(G\), a connected set \(X\subseteq V(G)\), and \(S\subseteq N_G(X)\), put}
\[
 \revblue{G_0(X,S)=G[X\cup S]-E(G[S]).}
\]
Thus local connections use only edges incident with \(X\).

\begingroup
\color{black}\hypersetup{linkcolor=black,citecolor=black,urlcolor=black}
\begin{lemma}\label{lem:local-ports}
Let \(\mathcal G=(G;A,B)\) be a nonfeasible rooted graph with a certificate. Assume that every nonfeasible rooted graph of smaller order has a certificate. Let \(\mathcal X\) be a minimum certificate in \(G\) with connected members.
\begin{enumerate}[label=\textup{(\roman*)},ref=\roman*,topsep=3pt,itemsep=2pt,parsep=0pt]
\item\label{item:local-ports}
For every \(X\in\mathcal X\), every \(S\subseteq N_G(X)\), and every partition of \(S\) into two nonempty sets \(S_1,S_2\),
the rooted graph \((G_0(X,S);S_1,S_2)\) is feasible.
\item\label{item:local-quotient}
The rooted graph \((G/\mathcal X;A,B)\) is not feasible.
\end{enumerate}
\end{lemma}

\begin{proof}
For \textup{(\ref{item:local-ports})}, fix \(X,S,S_1,S_2\) as in the statement and put \(L=G_0(X,S)\).
If one part is a singleton, say \(S_1=\{s\}\), take \(s\) and \(L[X\cup S_2]\) as the two connectors we desired.
Put \(q=|A\cup B|-1\) and \(d=|N_G(X)|\).
Suppose that \(\mathcal L=(L;S_1,S_2)\) is not feasible. Then \(v(L)=|X|+|S|\le |X|+q<|X|+q+1\le v(G)\).
By hypothesis, there exists a certificate \(\mathcal Y\) in \(L\) and \(\bigcup_{Y\in\mathcal Y}Y\subseteq X\).

Put $I=X\setminus\bigcup_{Y\in\mathcal Y}Y $ and $h=|I|$. Since \(G[X]\) is connected, \(h=0\) would force \(\mathcal Y=\{X\}\) and hence \(|S|=|N_L(X)|\le |S|-1\). Thus \(h\ge1\) and \(|N_L(Y)|\le |S|-1\) for each \(Y\in\mathcal Y\). Hence, $|N_G(Y)|\le |N_L(Y)|+|N_G(X)\setminus S| \le (|S|-1)+(d-|S|)=d-1\le q$. Let \(\mathcal X'=(\mathcal X\setminus\{X\})\cup\mathcal Y\), then \(\mathcal X'\) is legal.
Since \(\xi(\mathcal L,\mathcal Y)\le 1\), we have \(\rho_{L/\mathcal Y}(I)\le (|S|-1)h+1\). Thus, by \(d\le q\) and \(h\ge1\),
\[
 \begin{aligned}
 \rho_{G/\mathcal X'}(I)
 &=\rho_{L/\mathcal Y}(I)+|E_{G/\mathcal X'}(I,N_G(X)\setminus S)|\\
 &\le (|S|-1)h+1+(d-|S|)h=(d-1)h+1\le qh.
 \end{aligned}
\]
By \revadd{Observation~\ref{obs:excess-bookkeeping}}, we have $\xi(\mathcal G,\mathcal X')-\xi(\mathcal G,\mathcal X) \le \rho_{G/\mathcal X'}(I)-qh\le0.$
Thus \(\mathcal X'\) is a certificate with
\(\bigl|\bigcup\mathcal X'\bigr|=\bigl|\bigcup\mathcal X\bigr|-h<\bigl|\bigcup\mathcal X\bigr|\), contrary to the minimality of \(\mathcal X\).

For \textup{(\ref{item:local-quotient})}, suppose that \(G/\mathcal X\) has disjoint
\(A\)- and \(B\)-connectors \(H_A,H_B\).
For \(X\in\mathcal X\), set
\(P_X=N_G(X)\cap V(H_A)\) and \(D_X=N_G(X)\cap V(H_B)\).
If both sets are nonempty, \textup{(\ref{item:local-ports})} gives disjoint \(P_X\)- and \(D_X\)-connectors in \(G_0(X,P_X\cup D_X)\). If only one set is nonempty, join its vertices through \(G[X]\). Thus, replacing the added edges of \(H_A\) and \(H_B\) by these local connections yields vertex-disjoint \(A\)- and \(B\)-connectors in \(G\), a contradiction.

\end{proof}
\endgroup

\begin{lemma}\label{lem:local-root-star}
\revadd{Let \(\mathcal G=(G;A,B)\) be a nonfeasible rooted graph with a certificate. Assume that every nonfeasible rooted graph of smaller order has a certificate.
For each \(v\in A\), there is a certificate \(\mathcal X\) such that $\xi(\mathcal G,\mathcal X)+d_{G/\mathcal X}(v,A)\le |A|-1$.}
\end{lemma}

\begin{proof}
\revadd{Fix \(v\in A\). If some certificate \(\mathcal X\) satisfies \(\xi(\mathcal G,\mathcal X)\le0\), the claim follows from \(d_{G/\mathcal X}(v,A)\le |A|-1\). So \(\xi(\mathcal G,\mathcal X)=1\) for every certificate \(\mathcal X\). Choose a minimum certificate \(\mathcal X\) with connected members and put \(K=G/\mathcal X\). By Lemma~\ref{lem:local-ports}\textup{(\ref{item:local-quotient})}, \((K;A,B)\) is not feasible.}

\revadd{If \(K[A]\) were connected, \(K-A\) would contain no \(B\)-connector.
Hence \(|N_K(C)|\le |A|+|B|-1\) for every component \(C\) of \(K-(A\cup B)\), so their vertex sets form a legal collection in \(K\).
By Lemma~\ref{lem:composition}, there would be a legal collection \(\mathcal Z\) in \(G\) with \(V(G/\mathcal Z)=A\cup B\). Thus \(\xi(\mathcal G,\mathcal Z)=2\binom{|A\cup B|}{2}-(|A\cup B|-1)|A\cup B|=0\).
Then \(\mathcal Z\) would be a certificate, a contradiction. Thus \(K[A]\) is disconnected and \(d_K(v,A)\le |A|-2\), as required.}
\end{proof}

\begin{lemma}\label{lem:local-pointed}
Under the hypotheses of Lemma~\ref{lem:local-ports}, let
\(X\in\mathcal X\), \(v\in X\), and \revblue{\(S\subseteq N_G(X)\)}.
\revadd{For every partition of \(S\cup\{v\}\) into two nonempty sets \(S_1,S_2\), the rooted graph \((G_0(X,S);S_1,S_2)\) is feasible.}
\end{lemma}

\begin{proof}
\revadd{Put \(q=|A\cup B|-1\) and \(d=|N_G(X)|\).}
\revadd{Put \revblue{\(L=G_0(X,S)\)}, and suppose that
\(\mathcal L=(L;S_1,S_2)\) is not feasible.}
\revadd{Since \(|S|\le d\le q\) and all \(q+1\) roots of \(G\) lie outside \(X\),
\(v(L)=|X|+|S|\le |X|+q<v(G)\).}
\revadd{Thus \(\mathcal L\) and every nonfeasible rooted graph of smaller order than \(L\) have certificates.
By symmetry, assume \(v\in S_1\). Lemma~\ref{lem:local-root-star} gives a certificate \(\mathcal Y\) in \(L\) such that, with \(M=L/\mathcal Y\), \(\xi(\mathcal L,\mathcal Y)+d_M(v,S_1)\le |S_1|-1\).
Since \(S_1\cup S_2=S\cup\{v\}\),}
\[
 \revadd{\xi(\mathcal L,\mathcal Y)+d_M(v,S)
 \le |S_1|-1+d_M(v,S_2)\le |S|.}
\]
\revadd{Put \(I=X\setminus\bigcup_{Y\in\mathcal Y}Y\) and \(h=|I\setminus\{v\}|\).
Since \(v\in I\) and \(V(M)=I\cup S\), we have \(|I|=h+1\) and}
\[
 \revadd{\rho_M(I\setminus\{v\})=|S|h+\xi(\mathcal L,\mathcal Y).}
\]

\revadd{Let \(\mathcal X'=(\mathcal X\setminus\{X\})\cup\mathcal Y\).
For each \(Y\in\mathcal Y\), we have \(|N_L(Y)|\le |S|\) and $|N_G(Y)|\le |N_L(Y)|+|N_G(X)\setminus S| \le |S|+(d-|S|)=d\le q$. Thus \(\mathcal X'\) is legal. Moreover, }
\[
 \begin{aligned}
 \revadd{\rho_{G/\mathcal X'}(I)}
 &\revadd{\le \rho_M(I\setminus\{v\})+d_M(v,S)+(d-|S|)(h+1)}\\
 &\revadd{\le |S|h+|S|+(d-|S|)(h+1)=d(h+1)\le q(h+1).}
 \end{aligned}
\]
\revadd{By Observation~\ref{obs:excess-bookkeeping}, we have} \revadd{$\xi(\mathcal G,\mathcal X')-\xi(\mathcal G,\mathcal X) \le \rho_{G/\mathcal X'}(I)-q(h+1)\le0$.}
\revadd{Thus \(\mathcal X'\) is a certificate with \(\bigl|\bigcup\mathcal X'\bigr|=\bigl|\bigcup\mathcal X\bigr|-(h+1)<\bigl|\bigcup\mathcal X\bigr|\), contrary to the minimality of \(\mathcal X\).}
\end{proof}

\subsection{The structure of a minimum counterexample}\label{sec:structure}

\revadd{Let \(\mathcal G=(G;A,B)\) be a counterexample to Theorem~\ref{thm:main} of minimum order.
By symmetry, take \(k:=|A|\le r:=|B|\). Put \(T=A\cup B\) and \(F=V(G)\setminus T\).}

\revadd{If \(k=1\), let \(\mathcal X\) consist of the vertex sets of the components of \(G[F]\).
Each \(C\in\mathcal X\) satisfies \(|N_G(C)|\le |T|-1\), since otherwise \(G[C\cup B]\) would be a \(B\)-connector. Only roots remain in \(G/\mathcal X\), so \(\xi(\mathcal G,\mathcal X)=0\). Thus \(\mathcal X\) is a certificate, a contradiction. Hence \(2\le k\le r\). Since the empty collection is not a certificate,
\begin{equation}\label{eq:positive-excess}
 \xi(\mathcal G)\ge2.
\end{equation}
We may assume that \(G[T]\) is the complete bipartite graph with parts \(A\) and \(B\). Replacing \(G[T]\) by this graph preserves the nonfeasibility of \(\mathcal G\), its certificates, and \(v(G)\).}

\begin{claim}\label{clm:proper-density}
Let \(Y\) be a nonempty connected root-free set such that \(N_G[Y]\ne V(G)\). Then \(\rho_G(Y)\le(\revadd{|N_G(Y)|}-1)|Y|+1\).
\end{claim}

\begin{proof}
Put \(S=N_G(Y)\). If \(|S|\le3\), any linkage in \(G/Y\) can be expanded through \(Y\) since at most one side uses at least two vertices of \(S\). This contradicts Lemma~\ref{lem:no-safe}. Thus \(\revadd{|S|}\ge4\).

\revadd{By Lemma~\ref{lem:no-safe}, fix the \(B\)-connector \(K_B\) of a linkage in \(G/Y\). Choose an induced vertex-minimal \(A\)-connector \(K_A\) in \(G/Y-V(K_B)\) and put \(P=V(K_A)\cap S\). Since \(S\) is a clique in \(G/Y\), \(P\) is a clique in \(K_A\), so Theorem~\ref{thm:root-injection} applied in \(K_A\) gives \(|P|\le k\).
We know $|V(K_A) \cap S| \geq 2$ and $|V(K_B) \cap S| \geq 2$, since otherwise the linkage would expand through \(Y\) as above.
Thus \(|P|\ge2\) and \(|S\setminus P|\ge |V(K_B)\cap S|\ge2\).}

\revadd{Put \(H=G[Y\cup S]\) and \(\mathcal H=(H;P,S\setminus P)\).
Disjoint connectors for \(P\) and \(S\setminus P\) in \(H\) would replace the added edges used by \(K_A\) and \(K_B\), respectively, giving a linkage in \(G\). Thus \(\mathcal H\) is not feasible.
Since \(V(H)=N_G[Y]\subsetneq V(G)\), induction gives a certificate for \(\mathcal H\). Choose a minimum such certificate \(\mathcal Q\) with connected members.}

\revadd{Suppose \(\mathcal Q\ne\varnothing\) and take \(Q\in\mathcal Q\). Then \(\varnothing\ne Q\subseteq Y\) and \(N_H(Q)=N_G(Q)\).
By Lemma~\ref{lem:no-safe}, \(G/Q\) has disjoint \(A\)- and \(B\)-connectors \(K'_A,K'_B\). Put \(S_A=V(K'_A)\cap N_G(Q)\) and \(S_B=V(K'_B)\cap N_G(Q)\).
If both sets are nonempty, Lemma~\ref{lem:local-ports}\textup{(\ref{item:local-ports})} applied to \(Q\in\mathcal Q\) in \(\mathcal H\) gives disjoint \(S_A\)- and \(S_B\)-connectors in \(H_0(Q,S_A\cup S_B)\). If either set is empty, the other can be joined through \(G[Q]\) whenever needed. Replacing the added edges of \(K'_A,K'_B\) by these connections gives disjoint \(A\)- and \(B\)-connectors in \(G\), a contradiction.
Thus \(\mathcal Q=\varnothing\) and
\[
 1\ge\xi(\mathcal H,\varnothing)
   =\rho_H(Y)-(|S|-1)|Y|
   =\rho_G(Y)-(|S|-1)|Y|.
\]}
\end{proof}

\begin{claim}\label{clm:minimum-degree}
Every \(z\in F\) satisfies \(d_G(z)\ge\revadd{|T|+\xi(\mathcal G)-2}\). Moreover, every nonempty connected root-free set \(Y\) satisfies \(|N_G(Y)|\ge k+2\).
\end{claim}

\begin{proof}
The rooted graph \(\mathcal G_z=(G-z;A,B)\) is not feasible and has smaller order. \revadd{Choose a minimum certificate $\mathcal{X}$ of \(G-z\) with connected members.} Suppose that $X \neq \emptyset$ for $X\in\mathcal{X}$, then \(N_G(X)\subseteq N_{G-z}(X)\cup\{z\}\).

\revadd{By Lemma~\ref{lem:no-safe}, choose disjoint \(A\)- and \(B\)-connectors \(K_A,K_B\) in \(G/X\). Put $S_A=V(K_A)\cap N_G(X)$ and $S_B=V(K_B)\cap N_G(X)$. If either set is empty, the linkage lifts through \(G[X]\), so assume both are nonempty. We show that \((G[N_G[X]];S_A,S_B)\) is feasible. If \(z\notin S_A\cup S_B\), this follows from Lemma~\ref{lem:local-ports}\textup{(\ref{item:local-ports})} in \(G-z\). Otherwise choose \(w\in X\cap N_G(z)\). Apply Lemma~\ref{lem:local-pointed} in \(G-z\) with \(w\) in place of \(z\), then attach \(z\) by the edge \(wz\). The two local connectors replace the added edges of \(K_A,K_B\), giving a linkage in \(G\), a contradiction.} Thus $\mathcal{X}=\emptyset$ and $\revadd{\xi(\mathcal G_z)}=\revadd{\xi(\mathcal G)+|T|-1}-d_G(z)\le1$. This proves the degree bound.

\revadd{Suppose that a nonempty connected root-free set \(Y\) satisfies \(|N_G(Y)|\le k+1<|T|\).} By \revadd{Claim~\ref{clm:proper-density}} and \(d_G(y)\ge |T|+\xi(\mathcal G)-2 \ge |T|\),
\[
 \begin{aligned}
 \revadd{|N_G(Y)|\le |E_G(Y,N_G(Y))|}
 &=2\rho_G(Y)-\sum_{y\in Y}d_G(y)\\
 &\revadd{\le \bigl(2(|N_G(Y)|-1)-|T|\bigr)|Y|+2}\\
 &\revadd{\le 2|N_G(Y)|-|T|<|N_G(Y)|,}
 \end{aligned}
\]
\revadd{where the last line uses \(|Y|\ge1\) and \(2(|N_G(Y)|-1)\le2k\le |T|\). This contradiction proves the boundary bound.}
\end{proof}

\begin{claim}\label{clm:root-deletion}
For every \(b\in B\), the rooted graph
\((G-b;A,B\setminus\{b\})\) is feasible.
Moreover, every vertex of \(B\) has a neighbour in \(F\).
\end{claim}

\begin{proof}
Suppose that \(\mathcal G_b=(G-b;A,B\setminus\{b\})\) is not feasible. There exists a certificate \(\mathcal X\) such that \(|N_{G-b}(X)| \le \revadd{|T|-2}\) for each $X \in \mathcal{X}$. Thus \(|N_G(X)| \le \revadd{|T|-1}\). \revadd{Let \(W=V(G/\mathcal X)\setminus T\). Then}
\[
 \begin{aligned}
 \revadd{\xi(\mathcal G,\mathcal X)}
 &\revadd{=\rho_{(G-b)/\mathcal X}(W)+d_{G/\mathcal X}(b,W)-(|T|-1)|W|}\\
 &\revadd{=\xi(\mathcal G_b,\mathcal X)+d_{G/\mathcal X}(b,W)-|W|}\\
 &\revadd{\le\xi(\mathcal G_b,\mathcal X)\le1,}
 \end{aligned}
\]
contrary to the choice of \(G\).

If \(b\in B\) has no nonroot neighbour, the components $\mathcal{C}$ of \(G[F]\) form a legal collection. Morever, $\xi(\mathcal{G},\mathcal{C})=0$, again a contradiction.
\end{proof}

\begin{claim}\label{clm:no-full-star}
For every \(x\in F\), we have \(d_G(x,B)\le r-1\).
\end{claim}

\begin{proof}
Suppose that \(d_G(x,B)= r\) for $x \in F$, then \(G-B-x\) has no \(A\)-connector. Let \(C\) be a component of \(G[F\setminus\{x\}]\), then \(|N_G(C)|\le\revadd{|T|}\) and \(N_G[C]\ne V(G)\). 

Put \(\omega_C=\rho_G(C)-\revadd{(|T|-1)}|C|\).
\revadd{Claim~\ref{clm:proper-density}} gives
\begin{equation}\label{eq:component-excess}
 \omega_C\le1,\qquad
 \omega_C\le0\quad\text{if }|N_G(C)|\le\revadd{|T|-1}.
\end{equation}
We call \(C\) \emph{full} if \(|N_G(C)|=\revadd{|T|}\). A full component is adjacent to \(\{x\}\cup B\) and exactly \(k-1\) roots of \(A\). Thus
\begin{equation}\label{eq:full-star-excess}
 \begin{aligned}
 \revadd{\xi(\mathcal G)}
 &=\revadd{d_G(x,A)}+r-\revadd{(|T|-1)}+\sum_C\bigl(\rho_G(C)-\revadd{(|T|-1)}|C|\bigr)\\
 &=\revadd{d_G(x,A)}-(k-1)+\sum_C\omega_C.
 \end{aligned}
\end{equation}

Let \(m\) be the number of full components of \(G[F\setminus\{x\}]\). Since \(\xi(\mathcal G)\ge2\), equations \eqref{eq:component-excess} and \eqref{eq:full-star-excess} give $m\ge \sum_C\omega_C=\xi(\mathcal G)+k-1-d_G(x,A) \ge k-d_G(x,A)+1$. By Claim~\ref{clm:root-deletion}, \(G-B\) contains an \(A\)-connector, which must contain \(x\). \revadd{For each \(a\in A\), choose an \(a\)--\(x\) path in \(G-B\) meeting as few full components as possible. Thus the minimum number of full components met by an \(a\)--\(x\) path is at most $1$ since each full component is adjacent to $k-1$ roots of \(A\). The union of the chosen paths is therefore an \(A\)-connector in \(G-B\) meeting at most \(k-d_G(x,A)\) full components.} Since \(C\) is adjacent to every root in \(B\), \(G[C\cup B]\) is a disjoint \(B\)-connector, a contradiction.
\end{proof}

\begin{claim}\label{clm:singleton}
\revadd{For every \(b\in B\), there is a \((B\setminus\{b\})\)-connector \(G[D]\) in \(G-b\) such that \(J:=G-b-D\) is a vertex-minimal \(A\)-connector. Moreover, $N_G(D)\setminus A=V(J)\setminus A$ and $d_J(u)\le k$ for every $u\in V(J)\setminus A$.}
\end{claim}

\begin{proof}
\revadd{By Claim~\ref{clm:root-deletion}, choose disjoint \(A\)- and \((B\setminus\{b\})\)-connectors in \(G-b\), with \(G[D]\) of maximum possible order among the latter. Then \(J:=G-b-D\) contains the chosen \(A\)-connector. Let \(U=N_G(D)\setminus A\). Then every \(A\)-connector in \(J\) contains \(U\), otherwise we can enlarge \(D\) to \(D\cup\{u\}\).} Since \(\mathcal G\) is not feasible, \(b\) has no neighbour in \(D\). 

\revadd{Suppose \(Y\) is a component of \(J-(A\cup U)\), then \(N_J(Y) \subseteq A\cup U\). Thus every \(A\)-connector in \(J\) contains \(N_J(Y)\) and deleting $u$ for any \(u \in N_J(Y)\) leaves the others connected in \(J-\{u\}\). By Theorem~\ref{thm:root-injection}, we know \(|N_J(Y)|\le k\). Since \(Y\) is root-free and has no neighbour in \(D\), Claim~\ref{clm:minimum-degree} gives the contradiction $k+2\le |N_G(Y)|\le |N_J(Y)|+1\le k+1$.}

\revadd{Hence \(V(J)=A\cup U\). For any $v \in N_J(U)$, we know $N_J(u) \setminus \{v\}$ is in a component of $J-\{v\}$. Applying Theorem~\ref{thm:root-injection} to \(N_J(u)\) therefore gives \(d_J(u)\le k\).}
\end{proof}

\revadd{Fix \(b\in B\) and take \(D,J\) as in Claim~\ref{clm:singleton}. Put \(U=V(J)\setminus A\) and \(Z=N_G(b)\cap F\). Since \(b\notin N_G(D)\), we have \(Z=N_G(b)\cap U\), and \(Z\ne\varnothing\) by Claim~\ref{clm:root-deletion}.
Choose \(x\in Z\) and contract \(bx\) to a vertex \(w\) to obtain \(H\).}
\revadd{Put \(\mathcal H=(H;A,(B\setminus\{b\})\cup\{w\})\), then the graph \(\mathcal H\) is not feasible.} Let $b_x=|N_G(x)\cap B|$ and $c_x=|N_J(x)\cap Z|$, by Claim~\ref{clm:no-full-star} and Claim~\ref{clm:singleton}, we have
\begin{equation}\label{eq:contraction-parameters}
 \revadd{d_G(x,A)}+c_x\le d_J(x)\le k,\qquad b_x\le r-1.
\end{equation}
Besides,
\begin{equation}\label{eq:contraction-excess}
 \revadd{\xi(\mathcal H)}=\revadd{\xi(\mathcal G)+|T|-1-d_G(x,A)}-b_x-c_x\ge\revadd{\xi(\mathcal G)}\ge2.
\end{equation}

Since \(v(H)<v(G)\), by induction, we can choose a minimum certificate \(\mathcal X\) with connected members. Equation~\eqref{eq:contraction-excess} implies that \(\mathcal X\ne\varnothing\).

\begin{claim}\label{clm:contraction-boundary}
For every \(X\in\mathcal X\), both \(b\) and \(x\) belong to \(N_G(X)\).
\end{claim}

\begin{proof}
\revadd{Suppose that some \(X\in\mathcal X\) is adjacent to at most one of \(b,x\) in $G$.} By Lemma~\ref{lem:no-safe}, \(G/X\) has disjoint connectors \(K_A,K_B\) for \(A,B\), respectively. Set \(S_A=V(K_A)\cap N_G(X)\) and \(S_B=V(K_B)\cap N_G(X)\). \revadd{Let \(S_A'\) and \(S_B'\) be the images of \(S_A\) and \(S_B\) in \(H\) after contracting \(bx\).}

\revadd{If \(S_A'\) and \(S_B'\) are both nonempty, apply Lemma~\ref{lem:local-ports}\textup{(\ref{item:local-ports})} in \(H\) to \(X,S_A',S_B'\) to obtain disjoint local connectors. If one of these connectors uses \(w\), replace \(w\) by \(b\) or \(x\) as appropriate gives disjoint \(A\)- and \(B\)-connectors in \(G\). If \(S_A'\) or \(S_B'\) is empty, we likewise obtain disjoint \(A\)- and \(B\)-connectors in \(G\). In either case this contradicts the nonfeasibility of \(\mathcal G\).}
\end{proof}

\begin{claim}\label{clm:contraction-critical}
\revadd{We have \(\xi(\mathcal H,\mathcal X)=1\) and
\(\rho_H(X)=\rho_G(X)=(|T|-1)|X|+1\) for every \(X\in\mathcal X\).}
\end{claim}

\begin{proof}
\revadd{For \(X\in\mathcal X\), legality gives \(|N_H(X)|\le |T|-1\). If this inequality is strict, choose \(v\in X\) and replace \(X\) by \(X\setminus\{v\}\), omitting the empty set. The resulting collection \(\mathcal X'\) is legal since \(N_H(X\setminus\{v\})\subseteq N_H(X)\cup\{v\}\). Every neighbour of \(v\) in \(H/\mathcal X'\) lies in \(N_H(X)\). Observation~\ref{obs:excess-bookkeeping} with \(I=\{v\}\) gives}
\[
 \revadd{\xi(\mathcal H,\mathcal X')\le\xi(\mathcal H,\mathcal X)+|N_H(X)|-(|T|-1)\le1.}
\]
\revadd{This certificate deletes one fewer vertex, contrary to the minimality of \(\mathcal X\).} Thus \(|N_H(X)|=|T|-1\) and \(|N_G(X)|=\revadd{|T|}\) by \revadd{Claim~\ref{clm:contraction-boundary}}.

\revadd{Since \(N_G(X)\) has \(|T|\) vertices and contains the nonroot \(x\), some root lies outside \(N_G[X]\). By contraction and Claim~\ref{clm:proper-density}, \(\rho_H(X)\le\rho_G(X)\le(|T|-1)|X|+1\). Let \(\mathcal X''=\mathcal X\setminus\{X\}\). By minimality, \(\xi(\mathcal H,\mathcal X'')\ge2\). No member of \(\mathcal X''\) has a neighbour in \(X\), so \(\rho_{H/\mathcal X''}(X)=\rho_H(X)\). Observation~\ref{obs:excess-bookkeeping} with \(I=X\) gives}
\[
 \revadd{2\le\xi(\mathcal H,\mathcal X'')
 \le\xi(\mathcal H,\mathcal X)+\rho_H(X)-(|T|-1)|X|\le2.}
\]
\revadd{Equality throughout gives \(\xi(\mathcal H,\mathcal X)=1\) and \(\rho_H(X)=\rho_G(X)=(|T|-1)|X|+1\).}
\end{proof}

\revadd{Apply Observation~\ref{obs:excess-bookkeeping} to \(\mathcal X\) and the empty collection in \(H\). By Claim~\ref{clm:contraction-critical}, we know} $\xi(\mathcal H)-1 \le\sum_{X\in\mathcal X}\bigl(\rho_H(X)-(|T|-1)|X|\bigr)=|\mathcal X|$. \revadd{Substituting \eqref{eq:contraction-excess} yields}
\begin{equation}\label{eq:contraction-bag-count}
 \revadd{|\mathcal X|\ge\xi(\mathcal G)+|T|-2-d_G(x,A)-b_x-c_x.}
\end{equation}

\begin{claim}\label{clm:contraction-hitting}
\(X \cap N_J(x)\cap(U-Z) \neq \emptyset\) for each $X \in \mathcal X$.
\end{claim}

\begin{proof}
\revadd{Fix \(X\in\mathcal X\). If \(y\in X\cap N_J(x)\cap Z\), then contracting \(bx\) merges \(by\) and \(xy\), giving \(\rho_H(X)<\rho_G(X)\), contrary to Claim~\ref{clm:contraction-critical}. Thus \(X\cap N_J(x)\cap Z=\varnothing\). Since \(A \cap X=\emptyset\), it suffices to show that \(X\cap N_J(x)\ne\varnothing\).}

\revadd{Suppose \(X\cap N_J(x)=\varnothing\). By Claim~\ref{clm:contraction-boundary}, \(\{b,x\} \subseteq N_G(X)\). Let $qb \in E(G)$ with \(q\in X\), then \(q\in Z\subseteq U\). Hence \(X\) meets both \(J\) and \(D\). Put}
\[
 \revadd{S_A=N_J(X\cap U),\qquad S_D=N_{G[D]}(X\cap D).}
\]
\revadd{By our choice of $S_A,S_D$, we know \(x\notin S_A\) and \(S_A\cup S_D\subseteq N_H(X)\setminus\{w\}\). Apply Lemma~\ref{lem:local-pointed} in \(H\) with \(q\in X\) and root sets \(S_A\) and \(S_D\cup\{q\}\). The two disjoint local connectors avoid \(w\), so they are subgraphs of \(G\). Extend the first through \(J-X\) to include \(A\). Extend the two connectors and add the edge \(qb\) give a linkage for \(\mathcal G\), a contradiction. Hence \(X\cap N_J(x)\ne\varnothing\), as required.}
\end{proof}

\noindent \textbf{Proof of Theorem~\ref{thm:main}: }
Set $t=|N_J(x)\cap(U-Z)|=d_J(x)-\revadd{d_G(x,A)}-c_x$. The members of \(\mathcal X\) are disjoint, so
\revadd{Claim~\ref{clm:contraction-hitting}} gives \(\revadd{|\mathcal X|}\le t\).
On the other hand, \eqref{eq:contraction-bag-count} gives
\[
 \begin{aligned}
 \revadd{|\mathcal X|}-t
   &\revadd{\ge\xi(\mathcal G)+|T|-2-b_x-d_J(x)}\\
   &=\revadd{(\xi(\mathcal G)-2)+(r-b_x)+(k-d_J(x))}\\
   &\ge1,
 \end{aligned}
\]
using \(\revadd{\xi(\mathcal G)}\ge2\) and
\eqref{eq:contraction-parameters}. Combining with $|N_G(X)| \leq k+r-1$, we prove the existence assertion of Theorem~\ref{thm:main}.

\subsection[The two-root case]{\revadd{The two-root case}}\label{sec:two-root}

\revadd{When \(A=\{a_1,a_2\}\) and \(B\ne\varnothing\), Theorem~\ref{thm:main} and Lemma~\ref{lem:local-root-star} imply the bound of Du, Li, Xie and Yu~\cite{DuLiXieYu2024}. To state their bound in our notation, we define \(\delta\) for each \((A\cup B)\)-collection \(\mathcal X\) to be \(1\) if \(a_1a_2\notin E(G/\mathcal X)\) and \(0\) otherwise.}

\begin{corollary}[Du, Li, Xie and Yu~\cite{DuLiXieYu2024}]
\label{cor:two-root}
\revadd{Let \(r\ge1\) and let \(\mathcal G=(G;A,B)\) be a \((2,r)\)-rooted graph with \(A=\{a_1,a_2\}\). Either \(\mathcal G\) is feasible or there exists an \((A\cup B)\)-collection \(\mathcal X\) such that}
\begin{enumerate}[ref=\roman*,topsep=3pt,itemsep=2pt,parsep=0pt]
\item \revadd{\(|N_G(X)|\le r+1\) for every \(X\in\mathcal X\), and}
\item \revadd{\(e(\mathcal G/\mathcal X)-\delta\le(r+1)v(G/\mathcal X)-\binom{r+2}{2}\).}
\end{enumerate}
\end{corollary}

\begin{proof}
\revadd{Suppose that \(\mathcal G\) is not feasible. By Theorem~\ref{thm:main}, \(\mathcal G\) and every nonfeasible rooted graph of smaller order have certificates. Lemma~\ref{lem:local-root-star} with \(v=a_1\) gives a certificate \(\mathcal X\) such that}
\[
 \revadd{\xi(\mathcal G,\mathcal X)+d_{G/\mathcal X}(a_1,A)\le1.}
\]
\revadd{Legality gives \textup{(i)}. Since \(d_{G/\mathcal X}(a_1,A)=1-\delta\), we have \(\xi(\mathcal G,\mathcal X)\le\delta\), which gives \textup{(ii)} by the definition of excess.}
\end{proof}

\section{Nonseparating trees avoiding prescribed vertices}
\label{sec:applications}\label{sec:nonseparating}

Hong and Lai~\cite{HongLai2013} asked the
following question. For each \(k,\ell\ge1\), does sufficiently high connectivity guarantee a tree through any \(k\) prescribed vertices, with all leaves among them, whose deletion leaves an \(\ell\)-connected graph? Paths whose deletion leaves a \(2\)-connected graph have also been studied.
Kriesell~\cite{Kriesell2001} and Chen, Gould and Yu~\cite{ChenGouldYu2003} proved that every \(5\)-connected graph has such a path between any two specified vertices. Qi and Yan~\cite{QiYan2024} proved bounds when such paths must also avoid a prescribed vertex set. Hong, Kang and Yu~\cite{HongKangYu2015} studied related questions for cycles through a specified edge and avoiding a prescribed vertex set. The next lemma gives the nonseparating tree in Corollary~\ref{cor:nonseparating}.
For a singleton \(B\), its application below gives
\cite{HongLai2013}.

\begin{lemma}\label{lem:connected-complement}
\revadd{Let \(A\) and \(B\) be disjoint nonempty vertex sets of \(G\).
If \((G;A,B)\) is feasible and \(\kappa(G)>|A|\), then \(G\) has a nonseparating tree containing \(A\), avoiding \(B\), and with all its leaves in \(A\).}
\end{lemma}

\begin{proof}
Among all pairs \((K_A,K_B)\) such that \(K_A, K_B\) are \(A\)- and $B$-connector, we choose one maximizing \(v(K_B)\). Set \(P=G-V(K_B)\) and \(U=N_G(V(K_B))\setminus A\), then \(U\subseteq V(K_A)\setminus A\). Every \(A\)-connector in \(P\) contains \(U\). Indeed, omitting \(u\in U\) would leave \(V(K_B)\cup\{u\}\) in a larger component containing \(B\).

Let \(Y\) be a component of \(P-(A\cup U)\).
\revadd{Since \(N_P(Y)\subseteq A\cup U\), deleting any vertex of \(N_P(Y)\) leaves the others connected through \(Y\). Applying Theorem~\ref{thm:root-injection} with \(N_P(Y)\) gives \(|N_P(Y)|\le |A|\).} By the definition of \(U\), we know \(N_G(Y)=N_P(Y)\) and $N_G(Y)$ is a cut of $G$ separating \(Y\) from \(K_B\). This contradicts to \(\kappa(G)>|A|\).
Therefore \(V(G)=V(K_B)\cup A\cup U\). \revadd{Let \(T\) be a spanning tree of \(G[A\cup U]\), then all leaves of \(T\) are in \(A\) and \(T\) is a nonseparating tree containing \(A\) by \(G-V(T)=K_B\) is connected.}
\end{proof}

\begin{proof}[Proof of Corollary~\ref{cor:nonseparating}]
By Corollary~\ref{cor:connectivity}, \((G;A,B)\) is feasible.
\revadd{Since \(\kappa(G)\ge2(k+r-1)>|A|=k\), Lemma~\ref{lem:connected-complement} gives the required tree.}
\end{proof}

For \(r=1\), the bound \(k+1\) suffices. Write \(B=\{b\}\). If \(\kappa(G)\ge k+1\), then \(G-b\) is connected and \((G;A,B)\) is feasible. Lemma~\ref{lem:connected-complement} gives the required tree, which also recovers the bound of Hong and Lai.

\end{document}